\documentclass[english]{amsart}
\usepackage{babel}
\usepackage{dsfont}
\usepackage{amsmath,amsthm,amssymb,babel,amsfonts,graphics}
\usepackage{caption}
\usepackage{subcaption}
\usepackage{tikz}

\usepackage[pdftex,colorlinks]{hyperref}

\newcommand{\kom}[1]{}
\renewcommand{\kom}[1]{{\bf [#1]}}

\def\vint_#1{\mathchoice%
          {\mathop{\kern 0.2em\vrule width 0.6em height 0.69678ex depth -0.58065ex
                  \kern -0.8em \intop}\nolimits_{\kern -0.4em#1}}%
          {\mathop{\kern 0.1em\vrule width 0.5em height 0.69678ex depth -0.60387ex
                  \kern -0.6em \intop}\nolimits_{#1}}%
          {\mathop{\kern 0.1em\vrule width 0.5em height 0.69678ex
              depth -0.60387ex
                  \kern -0.6em \intop}\nolimits_{#1}}%
          {\mathop{\kern 0.1em\vrule width 0.5em height 0.69678ex depth -0.60387ex
                  \kern -0.6em \intop}\nolimits_{#1}}}
                  
                  \newcommand{\aveint}[2]{\mathchoice%
          {\mathop{\kern 0.2em\vrule width 0.6em height 0.69678ex depth -0.58065ex
                  \kern -0.8em \intop}\nolimits_{\kern -0.45em#1}^{#2}}%
          {\mathop{\kern 0.1em\vrule width 0.5em height 0.69678ex depth -0.60387ex
                  \kern -0.6em \intop}\nolimits_{#1}^{#2}}%
          {\mathop{\kern 0.1em\vrule width 0.5em height 0.69678ex depth -0.60387ex
                  \kern -0.6em \intop}\nolimits_{#1}^{#2}}%
          {\mathop{\kern 0.1em\vrule width 0.5em height 0.69678ex depth -0.60387ex
                  \kern -0.6em \intop}\nolimits_{#1}^{#2}}}

\usepackage{color}
\usepackage{epsfig}

\def\1{\raisebox{2pt}{\rm{$\chi$}}}

\newcommand{\dist}{\operatorname{dist}}

\newcommand{\kint}{\vint}

\newcommand{\eps}{\varepsilon}

\theoremstyle{plain}
\newtheorem{definition}{Definition}[section]

\newtheorem{theorem}[definition]{Theorem}
\newtheorem*{theorem*}{Main Theorem}
\newtheorem*{theorem**}{Main Theorem 2}
\newtheorem{corollary}[definition]{Corollary}
\newtheorem{lemma}[definition]{Lemma}

\newtheorem{remark}[definition]{Remark}

\theoremstyle{definition}

\theoremstyle{remark}

\numberwithin{equation}{section}

\begin{document}

\title[]{On boundedness of the game value function for tug-of-war with amplification}

\author{Jeongmin Han}
\address{Department of Mathematics and Creative Research Institute, Soongsil University, 
06978 Seoul, Republic of Korea}
\email{jeongmin.han@ssu.ac.kr}



\begin{abstract}
In this paper, we investigate the boundedness of functions satisfying a dynamic programming principle arising from a stochastic tug-of-war game with an amplification mechanism at each turn. 
We show that the corresponding game value function remains bounded when the amplification rate is sufficiently low. 
From the perspective of PDE theory, this boundedness is closely related to the eigenvalue problem of the normalized $p$-Laplacian.
\end{abstract}

\maketitle
\tableofcontents

\section{Introduction}

We established several properties of the value functions for tug-of-war games with damping in \cite{han2026tug}. 
A natural question is what happens when damping is replaced by amplification. 
To this end, we focus on a certain type of stochastic games including amplification of value functions and the related dynamic programming principle (DPP), which is given by
\begin{align}\label{dpp_gpl}
u_{\eps}(x)=\big(1+\gamma \eps^2\big)
\bigg\{ \frac{\alpha}{2}\bigg(\sup_{B_\eps(x)}u_{\eps}+\inf_{B_\eps(x)}u_{\eps} \bigg)
+\beta\kint_{B_\eps(x)}u_{\eps}(y)dy \bigg\}
\end{align}
for $\alpha,\beta\in (0,1)$ with $\alpha+\beta=1$ and small enough $\gamma>0$, with boundary data function $F\ge0$ in the outer $\eps$-strip of $\Omega$, $\Gamma_{\eps}=\{ x\in \mathbb{R}^n\backslash \Omega : \dist (x,\partial \Omega) \le \eps \}$.

Compared with the DPP \eqref{dpp_gpl} for $\gamma\le 0$, one main difference for $\gamma>0$ is that the maximum principle no longer holds.
This indicates that for $ \gamma> 0$, the boundedness of solutions to \eqref{dpp_gpl} is not guaranteed, even when the boundary data is bounded.
Hence, in this case, it becomes crucial to observe whether the solution to the DPP remains bounded or exhibits blow-up according to $\gamma$.
The main purpose of this paper is to investigate the boundedness of functions satisfying \eqref{dpp_gpl}; we state the main theorem as follows. 
\begin{theorem*} Let $0<\alpha<1$ and $\Omega\subset\mathbb{R}^n $ be a bounded domain. Then, 
for $0<\gamma<(1-\alpha)\frac{\pi^2}{8(n+2)}$ and small enough $\eps>0$, a function $u_{\eps}$ satisfying \eqref{dpp_gpl} in $B_1$ with boundary data $F $ in $\Gamma_{\eps} $ is  bounded.
Moreover,
$$ u_{\eps} \le C||F||_{\infty}$$
for some $C>0$ only depending on $n,\alpha$ and $\gamma$.
\end{theorem*}

Meanwhile, in PDE theory, the DPP  has a connection to the following PDE
\begin{align}\label{eq_fep}
\Delta_p^N u + \lambda u = 0,
\end{align}
where $\lambda=2(n+p)\gamma$ (We will observe this connection heuristically in Section \ref{ss22}).
Since $\lambda>0$, we directly see that this equation is an eigenvalue problem for the normalized $p$-Laplacian $\Delta_p^N$. 

\begin{center}
\begin{figure}[b]
    \centering
\begin{tikzpicture}[scale=2,>=stealth,font=\tiny]
  \draw[->] (-1.2,0) -- (1.2,0) node[right] {$x$}; 
  \draw[->] (0,-.4) -- (0,2) node[left] {$y$}; 
  \filldraw[black] (1,1) circle (1pt);
  \filldraw[black] (-1,1) circle (1pt);
  \node at (-.1,-.1) {$0$}; 
      \draw[red] plot [domain=-1:1,samples=200] (\x, {cos(deg(0.5*\x))/cos(deg(0.5))});
     \draw[green] plot [domain=-1:1,samples=200] (\x, {cos(deg(0.7*\x))/cos(deg(0.7))});
    \draw[blue] plot [domain=-1:1,samples=200] (\x, {cos(deg(\x))/cos(deg(1))});
  \foreach \x in {-1, 1}
    \draw (\x,0) node[below] {$\x$};
  \node[above left] at (0,.8) {$1$};
      \node[above, red] at (1.1,0.8) {$\lambda=0.5$};
      \node[above, green] at (0.5,1.25) {$\lambda=0.7$};
    \node[above, blue] at (1.1,1.1) {$\lambda=1$};
\end{tikzpicture}
    \caption{The graphs of solutions to $u''+\lambda u=0$ subject to $u(-1)=u(1)=1$ ($\lambda=0.5$ in red, $\lambda=0.7$ in green, and $\lambda=1$ in blue).}
    \label{fig:1}
\end{figure}
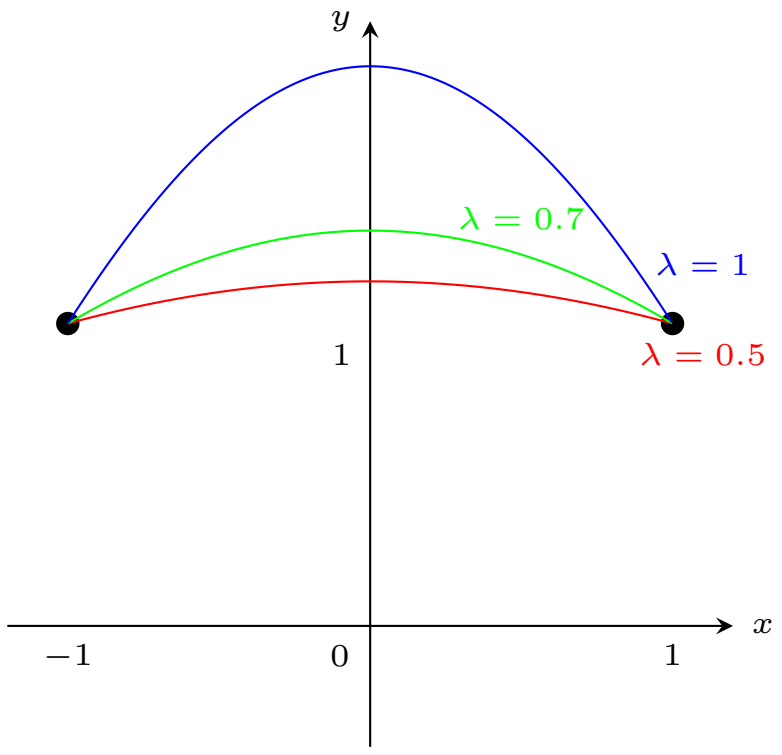
\end{center}

A supermartingale argument is crucial to verify boundedness of solutions to \eqref{dpp_gpl}.
To this end, we construct a certain type of auxiliary functions for the DPP.
These auxiliary functions can be obtained by solving a boundary value problem of the PDE \eqref{eq_fep}; 
Specifically, we employed the solutions to the problem in $1$-dimension as auxiliary functions; 
This approach has the advantage that the resulting function takes a simple form, which facilitates computation.
We can construct a supermartingale using such auxiliary functions, and this implies a boundedness estimate for \eqref{dpp_gpl}
by employing the optional stopping theorem.
Here we note that this method is valid for sufficiently small $\gamma$ (specifically, $\gamma<(1-\alpha)\frac{\pi^2}{8(n+2)}$) since we can only find nonnegative auxiliary functions in this case.
For instance, Figure \ref{fig:1} illustrates the dependence of the auxiliary functions, that is, the solutions of \eqref{eq_fep} on $\lambda$ for fixed boundary data.
We directly observe that the maximum value of the function increases sharply as $\lambda$ approaches a specific value, which is indeed the principal eigenvalue of the PDE problem.

Stochastic games are deeply connected to nonlinear PDE theory and, in fact, provide a useful probabilistic framework for understanding PDEs.
For a general theory of control processes including stochastic games, one can find several references such as \cite{MR601776,MR1199811}.
Tug-of-war can be considered a discrete scheme for $p$-Laplace type operators, an important example of nonlinear operators.
Since the pioneering works of \cite{MR2449057,MR2451291}, the theory of this game has undergone significant development such as \cite{MR2887928,MR3011990,MR3494400,MR3846232,MR4125101,MR4257616}.
The study of this game is closely related to mean value characterizations, which show the local behavior of solutions to the model equations; research on this topic can be found in \cite{MR2566554,MR2684311,MR2875296,MR3177660,MR3450753,teso2026game}.
Two particularly relevant works in the context of our problem are \cite{han2026tug,martinez2014limit}. \cite{han2026tug} dealt with the game including a constant damping rate as we mentioned earlier.
In \cite{martinez2014limit}, the authors considered eigenvalue problems for the normalized $p$-Laplacian, which is the model PDE of \eqref{dpp_gpl}. 
For further developments and other interesting aspects of stochastic games, see, for example, \cite{MR3893728,MR3977220,MR4496902,MR4565418,MR4684383,arroyo2024krylov}.

{\bf Acknowledgments} This research was supported by the National Research Foundation of Korea (NRF) grant funded by the Korean government (MSIT) in 2026 (RS-2026-25594586), the Basic Science Research Program through the National Research Foundation of Korea (NRF) funded by the Ministry of Education (RS-2021-NR060140) and by Global - Learning \& Academic research institution for Master's\textperiodcentered PhD students, and Postdocs (LAMP) Program of the National Research Foundation of Korea (NRF) grant funded by the Ministry of Education (RS-2025-25441317).

\section{Preliminaries}
\subsection{Game setting for \eqref{dpp_gpl}}
We first describe the stochastic game associated with \eqref{dpp_gpl}. 
We consider a two-player zero-sum game.
Let $\Omega \subset \mathbb{R}^{n}$ be a bounded domain, and set $\Omega_{\eps}:=\Omega \cup \Gamma_{\eps} $. 
Let $x_0\in\Omega$ be the initial position of the token.
At each turn, both players independently fix a strategy that determines how the token should be moved. We denote the strategies of Player I and Player II by $S_{\mathrm{I}}$ and $S_{\mathrm{II}}$, respectively.
At the beginning of each turn, a fair coin is tossed to determine which player controls the movement of the token. With probability $\alpha$, the winner of the coin toss moves the token to a point in $B_{\eps}(x_0)$ according to the prescribed strategy. With probability $\beta$, the token is instead moved randomly according to the uniform distribution on $B_{\eps}(x_0)$. We denote the new position of the token by $x_1$.
If $x_1\notin\Omega$, the game terminates, and Player II pays Player I the amount
$(1+\gamma\eps^2)F(x_1).$
If $x_1\in\Omega$, the same procedure is repeated from the new position $x_1$. Thus, we obtain a sequence of positions
$ x_0,x_1,x_2,\ldots$
until the token first exits $\Omega$. Let $\tau$ denote the first exit time, so that $x_\tau\in\Gamma_{\eps}$. At the end of the game, Player II pays Player I the payoff
$(1+\gamma\eps^2)^\tau F(x_\tau).$
Thus, the factor $(1+\gamma\eps^2)^\tau$ accounts for the cumulative effect of the discounting (or weighting) factor at each step of the game (We refer to \cite{MR3011990,MR3623556,MR3846232,MR4125101} for the case $\gamma=0$, and \cite{han2026tug} for the case $\gamma<0$).

We now give a more rigorous formulation of the game. We first introduce the history of the game, which consists of the first $k+1$ game states together with the outcomes of the first $k$ coin tosses. More precisely, the history up to time $k$ is represented by 
$$ \big( x_0,(c_1,x_1),\dots,(c_k,x_k) \big),$$ 
where $c_i\in \{ \textrm{I}, \textrm{II}, 0 \}$ denotes the outcome at the $i$-th step: $c_i=\mathrm{I}$ if Player I wins the coin toss, $c_i=\mathrm{II}$ if Player II wins, and $c_i=0$ if the random move is selected.
The history generates the natural filtration $\{\mathcal{F}_k \}_{k=0}$, where
$ \mathcal{F}_0 := \sigma (x_0)$ and
$$ \mathcal{F}_k := \sigma \big( x_0,(c_1,x_1),\dots,(c_k,x_k) \big) \qquad \textrm{for} \quad k\ge1.$$  
We next define a strategy. A strategy for each player is a collection of Borel-measurable functions that determines the direction of the token's movement based on the history of the game.
For $j \in \{ \textrm{I}, \textrm{II}\}$, let
$$S_j^k:
\big(\Omega_\eps\times
({\mathrm{I},\mathrm{II},0}\times\Omega_\eps)^k\big)
\to B_1  $$be a Borel-measurable function. Thus, given the history up to time $k$, the strategy $S_j^k$ determines a direction
$$
S_j^k\big(x_0,(c_1,x_1),\dots,(c_k,x_k)\big)
=s_j^k\in B_1.
$$

We also introduce two sequences of independent random variables, $ \{\xi_{k} \}_{k=0}\subset [0,1]$ and $ \{w_{k} \}_{k=0}\subset B_1$, where each $\xi_k$ is uniformly distributed on $[0,1]$ and each $w_k$ is uniformly distributed on $B_1$. These random variables are assumed to be independent of the initial position and of each other. 
Now we can define a sequence of vector-valued random variables $\{ X_{k}^{ x_{0}}\}_{k=0}$ with
$X_{0}^{ x_{0}} \equiv x_{0}$ and 
\begin{equation}\label{gadef}X_{k}^{x_{0}} =
\left\{ \begin{array}{llll}
X_{k-1}^{x_{0}}+\eps s_{\textrm{I}}^{k-1}& \textrm{if $0\le \xi_{k-1} < \frac{\alpha}{2}$,}\\
X_{k-1}^{x_{0}}+\eps s_{\textrm{II}}^{k-1} &  \textrm{if $ \frac{\alpha}{2} \le \xi_{k-1} < \alpha$,}  \\
X_{k-1}^{x_{0}}+\eps  w_k & \textrm{if $ \alpha< \xi_{k-1} \le 1$}.\\
\end{array} \right.
\end{equation}
Here, $s_j^{k-1}$ is determined by the strategy $S_j^{k-1}$ evaluated at the history up to time $k-1$. 

The game terminates when the token first reaches the boundary strip $\Gamma_\eps$. Thus, the stopping time is defined by
$$\tau= \min \{ k \ge 0 : X_{k}\in \Gamma_{\eps} \}. $$
Now the value functions for Player I and II are given by 
$$u_{\eps}^{\textrm{I}}(x_0)= \sup_{S_{\textrm{I}}}\inf_{S_{\textrm{II}}}\mathbb{E}_{S_{\textrm{I}},S_{\textrm{II}}}^{x_0}[(1+\gamma \eps^2)^{\tau} F(X_{\tau})]$$
and
$$u_{\eps}^{\textrm{II}}(x_0)= \inf_{S_{\textrm{II}}}\sup_{S_{\textrm{I}}}\mathbb{E}_{S_{\textrm{I}},S_{\textrm{II}}}^{x_0}[(1+\gamma \eps^2)^{\tau} F(X_{\tau})],$$
respectively.
We observe that $u_{\eps}^{\mathrm{I}}\leq u_{\eps}^{\mathrm{II}}$ by definition. If the two value functions coincide, we say that the game has a value and define the game value function by
$$
u_{\eps}:=u_{\eps}^{\mathrm{I}}=u_{\eps}^{\mathrm{II}}.
$$

\subsection{PDE-related heuristics}
\label{ss22}

In this subsection, we provide a heuristic derivation of the relation between \eqref{dpp_gpl} and its associated PDE problem. 
Although we do not establish a rigorous connection between the DPP and the PDE problem in this paper, the heuristic argument provides useful insight into the boundedness of solutions to \eqref{dpp_gpl}, which will be established in the next section. 
We refer to several preceding results on mean value characterizations of the $p$-Laplace equation and related problems; see, for example, \cite{MR2566554,MR2684311,MR2875296,MR3177660,MR4399821,teso2026game}. 

Let $u \in C^{2}(\overline{\Omega})$ be a function satisfying \begin{align}\label{mdeq}
    \Delta_{p}^{N} u+(p+n)\gamma u=0 .
\end{align} 
Assume that $x\in \Omega$ with $B_{\eps}(x)\subset\subset \Omega$ with small $\eps>0$. 
Then we first see that
\begin{align*}
\kint_{B_{\eps}(x)}u(y)dy= u(x)+\frac{\Delta u(x)}{2(n+2)}\eps^2 +o(\eps^2)
\end{align*}
by Taylor expansion.
Meanwhile, if $D u\neq 0$, we observe that
\begin{align*}
\frac{1}{2}\bigg(\sup_{B_\eps(x)}u+\inf_{B_\eps(x)}u \bigg)
&\approx \frac{1}{2} \bigg\{  u\bigg(x+\eps\frac{Du(x)}{|Du(x)|}\bigg) +u\bigg(x-\eps\frac{Du(x)}{|Du(x)|}\bigg)  \bigg\}
\\& = u(x)+\frac{\langle D^2u(x)Du(x),Du(x) \rangle}{2|Du(x)|^2}\eps^2+o(\eps^2)
\\& = u(x)+\frac{\Delta_{\infty}^{N}u(x)}{2}\eps^2+o(\eps^2).
\end{align*}
Therefore, for $\alpha=\frac{p-2}{p+n}$ and $\beta=\frac{n+2}{p+n}$, we have
\begin{align*}
&(1+\gamma \eps^2)\bigg\{ \frac{\alpha}{2}\bigg(\sup_{B_\eps(x)}u+\inf_{B_\eps(x)}u \bigg)
+\beta\kint_{B_\eps(x)}u(y)dy \bigg\}
\\ & \approx (1+\gamma \eps^2)\bigg(u(x)+\frac{\Delta_{p}^{N} u(x)}{2(p+n)}\eps^2 +o(\eps^2) \bigg)
\\ & = u(x) + \frac{1}{2}\bigg( \frac{\Delta_{p}^{N} u(x)}{p+n}+\gamma u \bigg)\eps^2+o(\eps^2).
\end{align*}
Now since we assumed $u$ is a solution of
\eqref{mdeq}
in $\Omega$, we conclude that
\begin{align*} 
u(x)\approx (1+\gamma \eps^2)\bigg\{ \frac{\alpha}{2}\bigg(\sup_{B_\eps(x)}u+\inf_{B_\eps(x)}u \bigg)
+\beta\kint_{B_\eps(x)}u(y)dy\bigg\}+o(\eps^2).
\end{align*} 

This observation suggests that $u_\eps$ satisfying \eqref{dpp_gpl} should exhibit behavior similar to that of solutions $u$ to \eqref{mdeq}.
Based on this observation, in the next section, we construct an auxiliary function using a solution of \eqref{mdeq} to establish the boundedness of $u_\eps$.

\color{black}

\section{$1$-dimensional case}
Before considering the general case, we first focus on the simplest case for \eqref{dpp_gpl}, that is, the $1$-dimensional case.
In this case, our DPP can be rewritten as
\begin{align}\label{dpp_1dim}
u_{\eps}(x)=\big(1+\gamma \eps^2\big)
\bigg\{ \frac{\alpha}{2}\bigg(\sup_{(x-\eps,x+\eps)}u_{\eps}+\inf_{(x-\eps,x+\eps)}u_{\eps} \bigg)
+\frac{\beta}{2\eps}\int_{x-\eps}^{x+\eps}u_{\eps}(y)dy \bigg\}.
\end{align}
To derive the boundedness of $u$ with the boundary data $F\ge0$,
it is enough to consider the case where the boundary data $||F||_{\infty}$.
Hence, by a proper scaling, we can set the domain $\Omega=(-1,1)$ and the boundary data $F\equiv1$ on $\Gamma_{\eps}=[-1-\eps,1]\cup[1,1+\eps]$.
Now we rewrite the DPP
\begin{align}\label{dpp_1dim2}
u_{\eps}(x)=\big(1+\gamma \eps^2\big)
\bigg\{ \frac{\alpha}{2}\bigg(\sup_{(x-\eps,x+\eps)}u_{\eps}+\inf_{(x-\eps,x+\eps)}u_{\eps} \bigg)
+\frac{\beta}{2\eps}\int_{x-\eps}^{x+\eps}u_{\eps}(y)dy \bigg\}.
\end{align}
Then, from \eqref{mdeq}, we can consider the following model problem 
\begin{align*}
\left\{ \begin{array}{ll}
(p-1)u''+2(p+1)\gamma u=0 & \textrm{in $ (-1,1)$,}\\
 u(-1)=u(1) = 1 , & \\
\end{array} \right.
\end{align*}
where $p\in(2,\infty)$ satisfies 
$\alpha=\frac{p-2}{p+n}$ and $\beta=\frac{n+2}{p+n}$.
We can directly solve this problem and the solution is
$$ u(x)=\frac{\cos \sqrt{\frac{2(p+1)\gamma}{p-1} }x}{\cos \sqrt{\frac{2(p+1)\gamma}{p-1} }}.$$
This heuristic shows that we may choose an auxiliary function having the form of $\cos ax$ with proper $a>0$ for the value function to get a uniform bound. 
Here, since the value function is given by 
$$u_{\eps}(x_0)=\sup_{S_{I}} \inf_{S_{II}}\mathbb{E}^{x_0}_{S_{I},S_{II}}[(1+\gamma\eps^2)^{\tau}F(X_{\tau})]=
\sup_{S_{I}} \inf_{S_{II}}\mathbb{E}^{x_0}_{S_{I},S_{II}}[(1+\gamma\eps^2)^{\tau}]\ge 0 ,$$
our auxiliary function must be positive. Hence $a$ has the condition $a<\frac{\pi}{2}$.

To get a uniform bound of the value function $u_{\eps}$,
we will construct a supermartingale $M_k$ as follows.
For any given $x_0\in(-1,1)$, we define $$M_0=\cos ax_0,$$ where $a>0$ is to be determined. Then we set
$$ M_k = (1+\gamma \eps^2)^k\cos aX_k . $$
We fix a strategy of Player II, say $S_{II}^{\ast}$, which moves the token from $x_k$ to $x_k+\eps$ if $x_k\ge0$, and $x_k-\eps$ otherwise.
Now we observe that
\begin{align*}
&\sup_{S_I}\mathbb{E}_{S_{I},S_{II}^{\ast}}^{x_{0}}[ M_{k+1} - M_{k} | \mathcal{F}_{k}] \\&
 =\sup_{S_I}\mathbb{E}_{S_{I},S_{II}^{\ast}}^{x_{0}}
[(1+\gamma \eps^2)^{k+1}\cos aX_{k+1}| \mathcal{F}_{k}] -  (1+\gamma \eps^2)^k\cos aX_k.
\end{align*}
Here if $|X_k|\ge \eps$, we have 
\begin{align*}
&  \sup_{S_I}\mathbb{E}_{S_{I},S_{II}^{\ast}}^{x_{0}}
[(1+\gamma \eps^2)^{k+1}\cos aX_{k+1}| \mathcal{F}_{k}]  
\\ & \le (1+\gamma \eps^2)^{k+1}
\bigg\{ \frac{\alpha}{2}(\cos a(|X_k|-\eps)+\cos a(|X_k|+\eps))+\frac{\beta}{2\eps}\int_{X_k-\eps}^{X_k+\eps} \cos ay \ dy  \bigg\}
\\ & =  (1+\gamma \eps^2)^{k+1}
\bigg\{ \frac{\alpha}{2}\cdot 2\cos a|X_k|\cos a\eps +\frac{\beta}{2a\eps}\cdot (\sin a(X_k+\eps)-\sin a(X_k-\eps)) \bigg\}
\\ & = (1+\gamma \eps^2)^{k+1}
\bigg\{ \alpha \cos aX_k\cos a\eps + \frac{\beta}{a\eps}\cos aX_k \sin a\eps \bigg\}
\\& = (1+\gamma\eps^2) M_k \bigg\{ \alpha \cos a\eps + \beta \frac{\sin a\eps}{a\eps} \bigg\}.
\end{align*}

On the other hand, when $|X_k|<\eps$, we also see that
\begin{align*}
&  \sup_{S_I}\mathbb{E}_{S_{I},S_{II}^{\ast}}^{x_{0}}
[(1+\gamma \eps^2)^{k+1}\cos aX_{k+1}| \mathcal{F}_{k}]  
\\ & \le (1+\gamma \eps^2)^{k+1}
\bigg\{ \frac{\alpha}{2}(1+\cos a(|X_k|+\eps))+\frac{\beta}{2\eps}\int_{X_k-\eps}^{X_k+\eps} \cos ay \ dy  \bigg\}
\\ & \le (1+\gamma \eps^2)^{k+1}
\bigg\{ \frac{\alpha}{2}(1+\cos 2a|X_k|)+\frac{\beta}{2\eps}\int_{X_k-\eps}^{X_k+\eps} \cos ay \ dy  \bigg\}
\\ & = (1+\gamma \eps^2)^{k+1}
\bigg\{ \alpha \cos^2 aX_k + \frac{\beta}{a\eps}\cos aX_k \sin a\eps \bigg\}
\\& \le (1+\gamma\eps^2) M_k \bigg\{ \alpha   + \beta \frac{\sin a\eps}{a\eps} \bigg\}.
\end{align*}

Since $\cos a\eps \le 1$, we finally get 
\begin{align*}
  \sup_{S_I}\mathbb{E}_{S_{I},S_{II}^{\ast}}^{x_{0}}[ M_{k+1} - M_{k} | \mathcal{F}_{k}] &\le  
  (1+\gamma\eps^2) M_k \bigg\{ \alpha   + \beta \frac{\sin a\eps}{a\eps} \bigg\} -M_k
  \\& = M_k \bigg\{ (1+\gamma\eps^2)\bigg( \alpha   + \beta \frac{\sin a\eps}{a\eps} \bigg)-1\bigg\} .
\end{align*}
Recall that $\alpha+\beta=1$.
Then we see that
\begin{align*}
    (1+\gamma\eps^2)\bigg( \alpha   + \beta \frac{\sin a\eps}{a\eps} \bigg)-1 &= (1+\gamma\eps^2)\bigg\{\alpha+(1-\alpha)\bigg(1- \frac{(a\eps)^2}{6}+ o(\eps^2)\bigg)  \bigg\} -1
    \\& =(1+\gamma\eps^2)\bigg\{ 1-(1-\alpha)\frac{(a\eps)^2}{6}  \bigg\}-1 +o(\eps^2).
\end{align*}
This implies that if we choose $a>0$ such that 
$$ (1-\alpha)\frac{a^2}{6} >\gamma $$ (i.e., $a>\sqrt{\frac{6\gamma}{1-\alpha}}$),
$M_k$ is a supermartingale for sufficiently small $\eps$ because if we set $s=(1-\alpha)\frac{a^2}{6} -\gamma >0$, we have
$$   (1+\gamma\eps^2)\bigg( \alpha   + \beta \frac{\sin a\eps}{a\eps} \bigg)-1 = -s\eps^2+o(\eps^2)$$
and this yields
\begin{align*}
   \sup_{S_I}\mathbb{E}_{S_{I},S_{II}^{\ast}}^{x_{0}}[ M_{k+1} - M_{k} | \mathcal{F}_{k}] \le    -sM_k\eps^2 +o(\eps^2) \le 0.
\end{align*}
But since the function $\cos ax$ must be positive in $(-1,1)$,
we have $a<\frac{\pi}{2}$.
Therefore, only in the case $\gamma <(1-\alpha)\frac{\pi^2}{24}$, we can construct such a supermartingale.
Since $\beta>0$, the game terminates almost surely, regardless of the strategies the two players choose
(see, for example, \cite[Section 2]{MR2887928}).
Now using the optional stopping theorem, it follows that  
\begin{align*}
     \sup_{S_{I}}\inf_{S_{II}}\mathbb{E}_{S_{I},S_{II}}^{x_0}[M_{\tau}|\mathcal{F}_0]&\le
\sup_{S_{I}}\inf_{S_{II}}\mathbb{E}_{S_{I},S_{II}}^{x_0}[(1+\gamma\eps^2)^{\tau} \cos a(1+\eps) ]
\\ &  \le \sup_{S_{I}} \mathbb{E}_{S_{I},S_{II}^{\ast}}^{x_0}[(1+\gamma\eps^2)^{\tau} \cos a(1+\eps) ]
\\ & \le M_0 =\cos x_0 \le 1. 
\end{align*}
Recall the definition of the value function
$$u_{\eps}(x_0)=
\sup_{S_{I}} \inf_{S_{II}}\mathbb{E}^{x_0}_{S_{I},S_{II}}[(1+\gamma\eps^2)^{\tau}],$$
we obtain $u_{\eps}(x_0)\le \frac{1}{\cos a(1+\eps)}$.
Hence, for sufficiently small $\eps>0$, we finally get $u_\eps \le C$ for some uniform bound $C>0$.
We can summarize this observation as the following theorem.
\begin{theorem}Let $0<\alpha<1$ and $0<\gamma<(1-\alpha)\frac{\pi^2}{24}$.
Then, for small enough $\eps>0$, a function $u_{\eps}$ satisfying \eqref{dpp_1dim} in $(-1,1)$ with boundary data $F\equiv1$ in $[-1-\eps,1]\cup[1,1+\eps] $ is bounded.
Moreover, 
$$ u_{\eps} \le C$$
for some $C>0$ only depending on $\alpha$ and $\gamma$.
\end{theorem}

We can generalize this result for any nonnegative data function.
\begin{corollary}Let $0<\alpha<1$ and $0<\gamma<(1-\alpha)\frac{\pi^2}{24}$.
Then, for small enough $\eps>0$, a function $u_{\eps}$ satisfying \eqref{dpp_1dim} in $(-1,1)$ with boundary data $F\ge0$ in $[-1-\eps,1]\cup[1,1+\eps] $ is bounded.
Moreover, 
$$ u_{\eps} \le C ||F||_{\infty}  $$ for some $C>0$ only depending on $\alpha$ and $\gamma$.
\end{corollary}

\section{$n$-dimensional case}
Now we consider the $n$-dimensional case based on the discussion in the previous section.
Throughout this section, we fix a bounded (connected) domain $\Omega\subset\mathbb{R}^n$ and a boundary data function $F:\Gamma_{\eps}\to \mathbb{R}$.

We first recall the definition of the value function $u_{\eps}$, that is,
$$u_{\eps}(x_0)=\sup_{S_{I}} \inf_{S_{II}}\mathbb{E}^{x_0}_{S_{I},S_{II}}[(1+\gamma\eps^2)^{\tau}F(X_{\tau})].$$
Since we assumed that $\Omega$ is bounded, we can set a sufficiently large ball $B$ which contains $\Omega$.
We also observe that the radius of $B$ is not less that $\frac{\textrm{diam} (\Omega)}{2} $. 
Thus, if we consider a game with the starting point $x_0$ under the same rule as the original game (we denote the exit time of this game by $\tau^{\ast}$), we see that
$$ u_{\eps}(x_0)\le \sup_{S_{I}} \inf_{S_{II}}\mathbb{E}^{x_0}_{S_{I},S_{II}}[(1+\gamma\eps^2)^{\tau^{\ast}}||F||_{\infty}]
=||F||_{\infty}\sup_{S_{I}} \inf_{S_{II}}\mathbb{E}^{x_0}_{S_{I},S_{II}}[(1+\gamma\eps^2)^{\tau^{\ast}} ] .$$
Hence, to verify a boundedness of $u_{\eps}$, it suffices to show that
\begin{align*}
 \sup_{S_{I}} \inf_{S_{II}}\mathbb{E}^{x_0}_{S_{I},S_{II}}[(1+\gamma\eps^2)^{\tau^{\ast}} ] \le C,   
\end{align*}
where $C\ge1$ is a constant depending only on $\alpha , n$ and $\textrm{diam} (\Omega) $.
We note that this quantity is the value function of the game with the boundary data $F\equiv1$ in $B$.
On the other hand, we can represent this by using the value function of the game in a unit ball by scaling the domain and the step size.
For example, if the radius of $B$ is $r>0$, we have
\begin{align*}
   \sup_{S_{I}} \inf_{S_{II}}\mathbb{E}^{x_0}_{S_{I},S_{II}}[(1+\gamma\eps^2)^{\tau^{\ast}} ] &
=\sup_{S_{I}'} \inf_{S_{II}'}\mathbb{E}^{x_0'}_{S_{I}',S_{II}'}\bigg[\bigg(1+\gamma\bigg(\frac{\eps}{r}\bigg)^2\bigg)^{\tau^{\ast}} \bigg] 
\\ & =\sup_{S_{I}'} \inf_{S_{II}'}\mathbb{E}^{x_0'}_{S_{I}',S_{II}'}[(1+\gamma(\eps')^2)^{\tau^{\ast}}  ] ,
\end{align*}
where $x_0'$ is the scaled starting point in a unit ball, $S_{I}',S_{II}'$ are the strategies of the game in a unit ball and $\eps'=\frac{\eps}{r}$ is the step size after scaling.
Hence, without loss of generality, we can focus on the game in the unit ball $B_1=B_1(0)$ with the boundary data $F\equiv1$.
For convenience, we write $\eps$ instead of $\eps'$ from now on.


Now we state the main result in this section.
\begin{theorem}\label{ndim}Let $0<\alpha<1$ and $0<\gamma<(1-\alpha)\frac{\pi^2}{8(n+2)}$.
Then, for small enough $\eps>0$, a function $u_{\eps}$ satisfying \eqref{dpp_gpl} in $B_1$ with boundary data $F\equiv1$ in $B_{1+\eps}\backslash B_1 $ is bounded.
Moreover,
$$ u_{\eps} \le C$$
for some $C>0$ only depending on $n,\alpha$ and $\gamma$.
\end{theorem}

\begin{proof}
Our strategy is not so different from the $1$-dimensional case. 
A supermartingale argument also plays an important role here, and we still use the cosine function as an auxiliary function for the sake of calculation convenience.

Similarly to the previous section, for a starting point $x_0\in B_1$ and $a>0$ (the range of $a$ will be determined later), we set
$$M_0=\cos a|x_0|.$$
We also define
$$ M_k = (1+\gamma \eps^2)^k\cos a|X_k| . $$
And we fix a strategy of Player II (say $S_{II}^{\ast}$) such that, at $x_k\in B_1$, moving the token to $x_k+\eps\frac{x_k}{|x_k|}$ when $x_k\neq0$, and $\eps \mathbf{e}_1=(\eps,0,\dots,0)$ when $x_k=0$. 
We will choose a suitable constant $a>0$ such that $M_k$ is a supermartingale. 

Observe that
\begin{align*}
&\sup_{S_I}\mathbb{E}_{S_{I},S_{II}^{\ast}}^{x_{0}}[ M_{k+1} - M_{k} | \mathcal{F}_{k}] \\&
 =\sup_{S_I}\mathbb{E}_{S_{I},S_{II}^{\ast}}^{x_{0}}
\big[(1+\gamma \eps^2)^{k+1}\cos a|X_{k+1}|\big| \mathcal{F}_{k}\big] -  (1+\gamma \eps^2)^k\cos a|X_k|.
\end{align*}
Again, we have  
\begin{align}\label{upeps}\begin{split}
&  \sup_{S_I}\mathbb{E}_{S_{I},S_{II}^{\ast}}^{x_{0}}
[(1+\gamma \eps^2)^{k+1}\cos aX_{k+1}| \mathcal{F}_{k}]  
\\ & \le (1+\gamma \eps^2)^{k+1}
\bigg\{ \frac{\alpha}{2}(\cos a(|X_k|-\eps)+\cos a(|X_k|+\eps))+\beta\kint_{B_{\eps}(X_k)} \cos a|y| \ dy  \bigg\}
\end{split}
\end{align}
when $|X_k|\ge\eps$,
and 
\begin{align}\label{dneps}\begin{split}
&  \sup_{S_I}\mathbb{E}_{S_{I},S_{II}^{\ast}}^{x_{0}}
[(1+\gamma \eps^2)^{k+1}\cos aX_{k+1}| \mathcal{F}_{k}]  
\\ & \le (1+\gamma \eps^2)^{k+1}
\bigg\{ \frac{\alpha}{2}(1+\cos a(|X_k|+\eps))+\beta\kint_{B_{\eps}(X_k)} \cos a|y| \ dy  \bigg\}
\end{split}
\end{align}
when $|X_k|<\eps$.
For a proper bound of $\kint_{B_{\eps}(X_k)} \cos a|y| \ dy $,
we can use the following estimate
 \begin{align}\label{te1}\kint_{B_{\eps}(X_k)} \cos a|y| \ dy \le \bigg( 1- \frac{(a\eps)^2}{2(n+2)} \bigg) \cos a|X_k|+o(\eps^2). 
 \end{align}
(see Lemma \ref{cosbdd} for the detail).

Now consider the case  $|X_k|\ge\eps$. Then combining \eqref{upeps} with \eqref{te1}, we observe that
\begin{align*}
&  \sup_{S_I}\mathbb{E}_{S_{I},S_{II}^{\ast}}^{x_{0}}
[(1+\gamma \eps^2)^{k+1}\cos aX_{k+1}| \mathcal{F}_{k}]  
\\ & \le  (1+\gamma \eps^2)^{k+1}
\bigg\{ \alpha \cos a|X_k|\cos a\eps +\beta \bigg( 1- \frac{(a\eps)^2}{2(n+2)} \bigg) \cos a|X_k|+o(\eps^2) \bigg\}
\\ & = (1+\gamma \eps^2)M_k \bigg\{ \alpha \cos a\eps +\beta \bigg( 1- \frac{(a\eps)^2}{2(n+2)} \bigg) +o(\eps^2)  \bigg\}
\end{align*}
and similarly, when  $|X_k|<\eps$, 
\begin{align*}
&  \sup_{S_I}\mathbb{E}_{S_{I},S_{II}^{\ast}}^{x_{0}}
[(1+\gamma \eps^2)^{k+1}\cos aX_{k+1}| \mathcal{F}_{k}]  
\\ & \le  (1+\gamma \eps^2)^{k+1}
\bigg\{ \frac{\alpha}{2}(1+\cos 2a|X_k|) +\beta \bigg( 1- \frac{(a\eps)^2}{2(n+2)} \bigg) \cos a|X_k|+o(\eps^2) \bigg\}
\\ & = (1+\gamma \eps^2)M_k \bigg\{ \alpha \cos^2 a|X_k| + \beta \bigg( 1- \frac{(a\eps)^2}{2(n+2)} \bigg) +o(\eps^2)  \bigg\}
\\ & \le  (1+\gamma \eps^2)M_k \bigg\{ \alpha  +\beta \bigg( 1- \frac{(a\eps)^2}{2(n+2)} \bigg) +o(\eps^2)  \bigg\}.
\end{align*}
Thus, in either case, we obtain that
\begin{align*}
 & \sup_{S_I}\mathbb{E}_{S_{I},S_{II}^{\ast}}^{x_{0}}[ M_{k+1} - M_{k} | \mathcal{F}_{k}] \\ &\le  
(1+\gamma \eps^2)M_k \bigg\{ \alpha  +\beta \bigg( 1- \frac{(a\eps)^2}{2(n+2)} \bigg) +o(\eps^2)  \bigg\} -M_k
  \\& = M_k \bigg\{ (1+\gamma\eps^2)\bigg( \alpha  +\beta \bigg( 1- \frac{(a\eps)^2}{2(n+2)} \bigg) +o(\eps^2) \bigg)-1\bigg\} 
  \\ & = M_k \bigg\{ (1+\gamma\eps^2)\bigg( 1-(1-\alpha) \frac{(a\eps)^2}{2(n+2)} \bigg) +o(\eps^2) \bigg)-1\bigg\}.
\end{align*}
We note that the last equality comes from $\alpha+\beta=1$.

Since $M_k\ge0$ for each $k$, if we choose $a>0$ such that
$$ (1+\gamma\eps^2)\bigg( 1-(1-\alpha) \frac{(a\eps)^2}{2(n+2)} \bigg) +o(\eps^2) \bigg)-1 \le 0,$$
$M_k$ becomes a supermartingale.
To do this, we set
$$ (1-\alpha)\frac{a^2}{2(n+2)}>\gamma$$
(that is, $a>\sqrt{\frac{2(n+2)\gamma}{1-\alpha}} $ ),
and it follows that
\begin{align*}
   \sup_{S_I}\mathbb{E}_{S_{I},S_{II}^{\ast}}^{x_{0}}[ M_{k+1} - M_{k} | \mathcal{F}_{k}]  \le 0.
\end{align*}
On the other hand, we also need to guarantee that our auxiliary function $\cos a|x|$ is positive in $B_1$.
This condition implies $a<\frac{\pi}{2}$, and hence
for $\gamma $ must be less that $(1-\alpha)\frac{\pi^2}{8(n+2)}$.
Now applying the optional stopping theorem, we obtain
\begin{align*}
 \sup_{S_{I}} \mathbb{E}_{S_{I},S_{II}^{\ast}}^{x_0}[(1+\gamma\eps^2)^{\tau} \cos a(1+\eps) ]
  \le M_0 =\cos x_0 \le 1. 
\end{align*}
Since the value function is given by
$$u_{\eps}(x_0)=
\sup_{S_{I}} \inf_{S_{II}}\mathbb{E}^{x_0}_{S_{I},S_{II}}[(1+\gamma\eps^2)^{\tau}],$$
we finally conclude that $u_{\eps}(x_0)\le \frac{1}{\cos a(1+\eps)}\le C$ for some $C>0$ provided that $\eps$ is small enough.
\end{proof}

The above result can be extended to the case of any bounded connected domain and any nonnegative boundary data.
\begin{corollary}Let $0<\alpha<1$ and $\Omega\subset\mathbb{R}^n $ be a bounded domain. Then, 
for $0<\gamma<(1-\alpha)\frac{\pi^2}{8(n+2)}$ and small enough $\eps>0$, a function $u_{\eps}$ satisfying \eqref{dpp_gpl} in $B_1$ with boundary data $F $ in $\Gamma_{\eps} $ is  bounded.
Moreover,
$$ u_{\eps} \le C||F||_{\infty}$$
for some $C>0$ only depending on $n,\alpha$ and $\gamma$.
\end{corollary}

\begin{remark}
We did not address the optimality of the upper bound for $\gamma$ in Theorem \ref{ndim}. To obtain a heuristic indication of the optimal bound for $\gamma$, we consider the PDE associated with the game.
In the $n$-dimensional case, such a problem can be written as
\begin{align} \label{pde_ndim}
\left\{ \begin{array}{ll}
\Delta_{p}^{N} u+2(p+n)\gamma u=0 & \textrm{in $ B_1$,}\\
 u=1   & \textrm{on $\partial B_1$.} \\
\end{array} \right.
\end{align}
Since the solution of this problem is radially symmetric,
we set a function $v$ such that $u(x)=v(|x|)$ and rewrite \eqref{pde_ndim} as
\begin{align} \label{pde_rs}
\left\{ \begin{array}{ll}
(p-1)v''+\frac{n-1}{r}v'+2(p+n)\gamma v=0 & \textrm{for $ 0<r<1$,}\\
 v(1)=1  . &  \\
\end{array} \right.
\end{align}
The solution of \eqref{pde_rs} is given by
$$ v(r)=\frac{r^{-\frac{n-2}{2}}J_{\frac{n-2}{2}}(\lambda r)}{J_{\frac{n-2}{2}}(\lambda )},$$
where $$ \lambda=\sqrt{\frac{2(p+n)\gamma}{p-1}}$$
and $J_k$ is the Bessel function of the first kind with order $k$ (see \cite{martinez2014limit} for the detail).

In connection with our problem, we are interested only in positive solutions.
To ensure positivity, we require $\lambda$ to be smaller than the first zero of $J_{\frac{n-2}{2}}$, which we denote by $J_{\frac{n-2}{2}}^{\ast}$.
Then we can expect that
$$ \gamma <\frac{p-1}{2(p+n)}(J_{\frac{n-2}{2}}^{\ast})^2 
= \frac{2+n\alpha}{4+2n+2n^2(1-\alpha)}(J_{\frac{n-2}{2}}^{\ast})^2$$
would be a necessary condition for the boundedness of the associated value function.
\end{remark}
\appendix

\section{Proof of Lemma \ref{cosbdd}}
\label{appa}

In this section, we give the proof of the estimate \eqref{te1}.

\begin{lemma} \label{cosbdd} For $a>0$ and $X_k \in B_1$, we have
   $$\kint_{B_{\eps}(X_k)} \cos a|y| \ dy \le \bigg( 1- \frac{(a\eps)^2}{2(n+2)} \bigg) \cos a|X_k|+o(\eps^2). $$ 
\end{lemma}
\begin{proof}
    
We first observe that
\begin{align*}
   \kint_{B_{\eps}(X_k)} \cos a|y| \ dy &= \kint_{B_{1}(0)} \cos a|X_k+\eps y| \ dy  \\&
   \le \kint_{B_{1}(0)} \cos a\bigg|X_k+\eps \frac{\langle y,X_k \rangle}{|X_k|^2} X_k\bigg| \ dy 
\end{align*}
(here $\langle x_1,x_2\rangle$ means the standard inner product of $x_1$ and $x_2$).
It follows that
\begin{align*}
 \kint_{B_{1}(0)} \cos a\bigg|X_k+\eps \frac{\langle y,X_k \rangle}{|X_k|^2} X_k\bigg| \ dy &
 =  \kint_{B_{1}(0)} \cos \bigg(a|X_k|\bigg|1+\eps \frac{\langle y,X_k \rangle}{|X_k|^2}\bigg|\bigg) \ dy
 \\ & = \kint_{B_{1}(0)} \cos a\bigg(|X_k|+\eps \frac{\langle y,X_k \rangle}{|X_k| } \bigg) \ dy.
\end{align*}
Since $B_1$ is radially symmetric, we have
\begin{align*}
\kint_{B_{1}(0)} \cos a\bigg(|X_k|+\eps \frac{\langle y,X_k \rangle}{|X_k| } \bigg) \ dy &
 =  \kint_{B_{1}(0)} \cos a (|X_k|+\eps  \langle y, \mathbf{e}_1 \rangle ) \ dy
 \\ & = \kint_{B_{1}(0)} \cos a (|X_k|+\eps  y_1 ) \ dy,
\end{align*}
where $y_1$ is the first coordinate of $y$. Now we observe
\begin{align*}
    &\kint_{B_{1}(0)} \cos a (|X_k|+\eps  y_1 ) \ dy \\& =\frac{\int_{B_{1}(0)} \cos a (|X_k|+\eps  y_1 ) \ dy }{|B_1|}
    \\ & =\frac{\int_{-1}^{1} \cos a (|X_k|+\eps  y_1 )(1-y_1^2)^{\frac{n-1}{2}}|B_1^{n-1}| \ dy }{|B_1|}
    \\ & =\frac{|B_1^{n-1}|}{|B_1|}\int_{0}^{1} \big(\cos a (|X_k|+\eps  y_1 )+\cos a (|X_k|-\eps  y_1 )\big)(1-y_1^2)^{\frac{n-1}{2}} \ dy 
    \\ & =\frac{|B_1^{n-1}|}{|B_1|}\int_{0}^{1} 2\cos a|X_k|\cos a\eps y_1 \cdot(1-y_1^2)^{\frac{n-1}{2}} \ dy 
    \\ & =\frac{2\Gamma(\frac{n}{2}+1)}{\Gamma(\frac{n+1}{2})\sqrt{\pi}}\cos a|X_k|\int_{0}^{1}  \cos a\eps y_1 \cdot(1-y_1^2)^{\frac{n-1}{2}} \ dy 
\end{align*}
($|B_1^{n-1}|$ is volume of an $(n-1)$-dimensional unit ball).

Now for small $\eps>0$, we can use $\cos a\eps y_1= 1-\frac{(a\eps y_1)^2}{2}+o(\eps^2)$ and hence
\begin{align*}
    &\int_{0}^{1}  \cos a\eps y_1 \cdot(1-y_1^2)^{\frac{n-1}{2}} \ dy 
    \\&= \int_{0}^{1} \bigg( 1-\frac{(a\eps y_1)^2}{2}+o(\eps^2) \bigg)\cdot(1-y_1^2)^{\frac{n-1}{2}} \ dy 
    \\&=\int_{0}^{1} \bigg(  (1-y_1^2)^{\frac{n-1}{2}}-\frac{(a\eps)^2}{2}y_1^2 (1-y_1^2)^{\frac{n-1}{2}} \bigg) \ dy + o(\eps^2).
\end{align*}
From the well-known fact
$$ \int_0^1 t^{x-1}(1-t)^{y-1} dt=\frac{\Gamma(x)\Gamma(y)}{\Gamma(x+y)},$$
we have
\begin{align*}
&    \int_{0}^{1} \bigg(  (1-y_1^2)^{\frac{n-1}{2}}-\frac{(a\eps)^2}{2}y_1^2 (1-y_1^2)^{\frac{n-1}{2}} \bigg) \ dy + o(\eps^2)
\\ & =\frac{\Gamma(\frac{n+1}{2})\Gamma(\frac{1}{2})}{2\Gamma(\frac{n}{2}+1)}-\frac{(a\eps)^2}{2} \frac{\Gamma(\frac{n+1}{2})\Gamma(\frac{3}{2})}{2\Gamma(\frac{n}{2}+2)} + o(\eps^2)
\end{align*}
Therefore, we finally get
\begin{align}\begin{split}
    &\kint_{B_{1}(0)} \cos a (|X_k|+\eps  y_1 ) \ dy =
    \bigg( 1- \frac{(a\eps)^2}{2(n+2)} \bigg) \cos a|X_k|+o(\eps^2),
\end{split}
\end{align}
and this completes the proof.
\end{proof}

\end{document}